\documentclass[11pt,reqno]{amsart}
\usepackage{amsmath,amssymb}
\usepackage[letterpaper,textwidth=6.1in,textheight=8.6in,centering]{geometry}
\usepackage{microtype}
\usepackage[hidelinks]{hyperref}
\hypersetup{pdftitle={Fredholm composition and weighted composition operators on BMOA}}
\DeclareMathOperator{\BMOA}{BMOA}
\DeclareMathOperator{\VMOA}{VMOA}
\DeclareMathOperator{\Aut}{Aut}
\DeclareMathOperator{\ran}{ran}
\DeclareMathOperator{\ind}{ind}

\newtheorem{theorem}{Theorem}[section]
\newtheorem{corollary}[theorem]{Corollary}
\newtheorem{lemma}[theorem]{Lemma}
\theoremstyle{remark}
\newtheorem{remark}[theorem]{Remark}
\newtheorem{example}[theorem]{Example}
\numberwithin{equation}{section}

\title[Fredholm composition operators on BMOA]
{Fredholm composition and weighted composition operators on BMOA}

\author{Xiangling Zhu}

\address{Xiangling Zhu, University of Electronic Science and Technology of China, Zhongshan Institute, Zhongshan 528402, Guangdong, P.~R.~China.}
\email{jyuzxl@163.com}

\date{}


\begin{document}

\begin{abstract}
We prove that a bounded weighted composition operator
$W_{u,\varphi}f=u(f\circ\varphi)$ on $\BMOA$, the space of
analytic functions of bounded mean oscillation, is Fredholm
if and only if the norm closure of its range has finite
codimension. In particular, norm-dense range is equivalent
to invertibility. The proof uses a subsequence interpolation
property for logarithmically normalized point evaluations,
established by localizing normalized Cauchy kernels.

We also give an explicit function-theoretic Fredholm criterion:
$\varphi$ must be a disk automorphism and $u$ must be a pointwise
multiplier of $\BMOA$ bounded away from zero near the unit circle.
The interior zeros of $u$, counted with multiplicity, determine
the range and the Fredholm index. Invertibility is equivalent
to Fredholmness with index zero. As a further consequence,
we determine the Fredholm essential spectrum of multiplication
operators on $\BMOA$.
\end{abstract}
\maketitle

\section{Introduction}

Let $\mathbb D$ denote the open unit disk and $\partial\mathbb D$
its boundary. For $a\in\mathbb D$, let
\[
  \sigma_a(z)=\frac{a-z}{1-\overline a z}.
\]
Throughout this paper, we equip $\BMOA=\BMOA(\mathbb D)$ with the
equivalent norm
\begin{equation}\label{eq:norm}
  \|f\|_{\BMOA}=|f(0)|+\|f\|_*,
  \qquad
  \|f\|_*=\sup_{a\in\mathbb D}
      \|f\circ\sigma_a-f(a)\|_{H^2},
\end{equation}
where $H^2$ denotes the Hardy space on $\mathbb D$. Given a
holomorphic self-map $\varphi$ of $\mathbb D$ and a holomorphic
function $u$ on $\mathbb D$, we consider the composition,
multiplication, and weighted composition operators defined by
\[
  C_\varphi f=f\circ\varphi,\qquad
  M_u f=uf,\qquad
  W_{u,\varphi}f=u(f\circ\varphi).
\]
Recall that a bounded linear operator $T$ on a Banach space is
Fredholm if its range is closed and both its kernel and the
quotient space by its range are finite-dimensional. The index
of a Fredholm operator is given by
\[
  \ind T=\dim\ker T-\operatorname{codim}\ran T.
\]

The Fredholm theory of composition operators on spaces of
holomorphic functions goes back to the work of Cima, Thomson,
and Wogen \cite{CTW}, who characterized Fredholm composition
operators on $H^2$. Bourdon \cite{Bourdon} gave a unified
treatment of Fredholm multiplication and composition operators
on $H^2$, and MacCluer \cite{MacCluer} studied Fredholm
composition operators on several Hilbert spaces of holomorphic
functions in one and several variables. For composition operators
on $\BMOA$, Galindo and Lindstr\"om
\cite[Corollary~2.6(b)]{GL} obtained a Fredholm criterion under
the assumption that $C_\varphi(\VMOA)\subseteq\VMOA$, where
$\VMOA$ denotes the subspace of $\BMOA$ consisting of functions
of vanishing mean oscillation.

In the weighted setting, Hyv\"arinen, Lindstr\"om, Nieminen,
and Saukko \cite[Theorem~3.6]{HLNS} related the Fredholmness of
weighted composition operators to that of multiplication
operators and to the automorphism property of the inducing map.
Their result applies to a class of Banach spaces of holomorphic
functions in which the polynomials are norm dense. Cao, He,
and Li \cite{CHL} investigated Fredholm composition and weighted
composition operators under more general hypotheses. Related
results for multiplication operators, including a description
of their Fredholm essential spectra, were obtained by Bourdon
and Fatehi \cite{BF} for a class of spaces whose defining
assumptions include the norm density of polynomials.

Since the norm closure of the polynomials in $\BMOA$ is
$\VMOA$, the results requiring norm density of polynomials
do not apply directly to $\BMOA$. On the other hand, the
general theorem of Cao, He, and Li
\cite[Theorem~1.2]{CHLpreprint} already gives the characterization
of Fredholm composition operators on $\BMOA$ stated in
Corollary~\ref{cor:unweighted} below. Indeed, point evaluations
on $\BMOA$ are continuous and linearly independent, disk
automorphisms induce bounded composition operators, and
multiplication by $z$ is bounded. The required nonextension
property also holds. To see this, let $\Omega$ be a domain
properly containing $\mathbb D$ and choose
$\zeta\in\Omega\cap\partial\mathbb D$. The function
\[
  f_\zeta(z)=\log 2-\log(1-\overline\zeta z)
\]
belongs to $\BMOA$, since its imaginary part is bounded
(see Lemma~\ref{lem:evaluation}), but cannot be extended
holomorphically across $\zeta$. Under the same space hypotheses, the weighted Fredholm
criterion in \cite[Theorem~5.3]{CHLpreprint} relates
Fredholmness of the weighted operator to Fredholmness of its
multiplication and composition factors. Thus the automorphism
requirement in the weighted setting is not presented here
as a new general principle. Our argument gives a direct
$\BMOA$ proof and an explicit criterion on the weight, rather
than leaving the multiplication factor in operator-theoretic
form.

For weighted composition operators on $\BMOA$, the role of
the weight is closely connected with the multiplier algebra
of $\BMOA$. Stegenga \cite{Stegenga} characterized the
pointwise multipliers of $\BMOA$ in terms of logarithmic mean
oscillation. The formulation in terms of Poisson integrals
due to Ortega and F\`abrega \cite[Theorem~2.9]{OF} gives
condition \eqref{eq:multiplier} below, together with the
requirement that the multiplier be bounded.

There is also an extensive literature on the boundedness and
compactness of composition and weighted composition operators
on $\BMOA$. Bourdon, Cima, and Matheson \cite{BCM} obtained
a compactness criterion for composition operators, and Laitila
\cite{Laitila} studied boundedness and compactness in the weighted
case. Essential-norm estimates were established by Galindo,
Laitila, and Lindstr\"om \cite{GLL} for composition operators
and by Laitila and Lindstr\"om \cite{LL} for weighted composition
operators. Laitila, Lindstr\"om, and Norrbo \cite{LLN} further
investigated compactness, weak compactness, and complete
continuity on $\BMOA$. Extensions of parts of this theory to
weighted $\BMOA$ and $\VMOA$ spaces were obtained by Norrbo
\cite{Norrbo}.

The principal contribution of this paper is to show that,
for bounded weighted composition operators on $\BMOA$,
finite codimension of the norm closure of the range forces
the range itself to be closed and the operator to be Fredholm
(Theorem~\ref{thm:closure}). This hypothesis is weaker than
finite algebraic codimension of the range. In particular,
norm-dense range forces invertibility. To establish this
result, we first give a direct function-theoretic
characterization of Fredholm weighted composition operators
on $\BMOA$. More precisely, we express Fredholmness in terms
of the automorphism property of $\varphi$, the logarithmic
mean oscillation of $u$, and the behavior of $|u|$ near the
unit circle. We also determine the range and show that the
index is completely determined by the zeros of the weight,
counted with multiplicity.

\begin{theorem}\label{thm:fredholm}
Let $u$ be holomorphic on $\mathbb D$, and let $\varphi$ be a
holomorphic self-map of $\mathbb D$. Then $W_{u,\varphi}$ is
Fredholm on $\BMOA$ if and only if the following conditions hold.
\begin{enumerate}
\item $\varphi\in\Aut(\mathbb D)$.
\item $u\in H^\infty(\mathbb D)$ and
\begin{equation}\label{eq:multiplier}
  \sup_{a\in\mathbb D}
      \log\frac{2}{1-|a|^2}\,
      \|u\circ\sigma_a-u(a)\|_{H^2}<\infty.
\end{equation}
\item
\begin{equation}\label{eq:annulus}
  \liminf_{|z|\to1}|u(z)|>0.
\end{equation}
\end{enumerate}
If $W_{u,\varphi}$ is already bounded on $\BMOA$, conditions
{\rm(1)} and {\rm(3)} are sufficient for Fredholmness.

Under these conditions, let $a_1,\ldots,a_k$ be the distinct zeros
of $u$ in $\mathbb D$, with respective multiplicities
$m_1,\ldots,m_k$. Then
\begin{align}
  \ker W_{u,\varphi}&=\{0\}, \label{eq:kernel}\\
  \ran W_{u,\varphi}
    &=\bigl\{g\in\BMOA:
      g^{(j)}(a_i)=0\text{ for }1\le i\le k,\ 0\le j<m_i\bigr\},
      \label{eq:range}\\
  \ind W_{u,\varphi}&=-\sum_{i=1}^k m_i.
      \label{eq:index}
\end{align}
If $u$ has no zeros in $\mathbb D$, the conditions in
\eqref{eq:range} are vacuous and the sum in \eqref{eq:index}
is understood to be zero.
\end{theorem}

The necessity of the automorphism condition is proved by
considering normalized point evaluations near the unit circle.
Along a sequence tending to the boundary, these functionals
have no norm-convergent subsequence. If the images of the
sequence under $\varphi$ remain in a compact subset of
$\mathbb D$, however, their images under the adjoint of
$W_{u,\varphi}$ have a norm-convergent subsequence. This is
incompatible with the existence of a bounded right inverse
modulo a finite-rank operator. Lemma~\ref{lem:fredholm} allows
us to use this argument without appealing to weak-star
convergence of the normalized evaluations. Once $\varphi$ is
shown to be an automorphism, the problem reduces to the
Fredholmness of $M_u$. Division by a finite Blaschke product
then gives the range description and the index formula.

Theorem~\ref{thm:fredholm} has several consequences. The first
concerns invertibility. Function-theoretic conditions for the
invertibility of weighted composition operators were obtained
by Bourdon \cite{BourdonInvertible}, and the general invertibility
theorem of Mas and Vukoti\'c
\cite[Sections~2.2--2.3 and Theorem~2.1]{MasVukotic} applies,
in particular, to $\BMOA$. The following corollary expresses
the invertibility criterion in terms of logarithmic mean
oscillation and identifies the invertible weighted composition
operators on $\BMOA$ with the Fredholm ones of index zero.

\begin{corollary}\label{cor:invertible}
Let $u$ be holomorphic on $\mathbb D$, and let $\varphi$ be a
holomorphic self-map of $\mathbb D$. The following conditions
are equivalent.
\begin{enumerate}
\item $W_{u,\varphi}$ is bounded and invertible on $\BMOA$.
\item $W_{u,\varphi}$ is bounded and surjective onto $\BMOA$.
\item $\varphi\in\Aut(\mathbb D)$, $u\in H^\infty(\mathbb D)$,
condition \eqref{eq:multiplier} holds, and
\begin{equation}\label{eq:global-lower}
  \inf_{z\in\mathbb D}|u(z)|>0.
\end{equation}
\item $W_{u,\varphi}$ is Fredholm on $\BMOA$ and has index zero.
\end{enumerate}
If $W_{u,\varphi}$ is already bounded on $\BMOA$, it is invertible
if and only if $\varphi\in\Aut(\mathbb D)$ and
\eqref{eq:global-lower} holds. In this case,
\begin{equation}\label{eq:inverse}
  W_{u,\varphi}^{-1}f
    =\frac{f\circ\varphi^{-1}}{u\circ\varphi^{-1}}
    =W_{1/(u\circ\varphi^{-1}),\,\varphi^{-1}}f.
\end{equation}
\end{corollary}

Taking $u\equiv1$ in Theorem~\ref{thm:fredholm} recovers the
Fredholm criterion for composition operators on $\BMOA$.
We also obtain a statement about the algebraic codimension
of the range when $\varphi$ is not an automorphism.

\begin{corollary}\label{cor:unweighted}
Let $\varphi$ be a holomorphic self-map of $\mathbb D$. The
following conditions are equivalent on $\BMOA$:
\begin{align*}
  C_\varphi\text{ is Fredholm}
  &\quad\Longleftrightarrow\quad C_\varphi\text{ is invertible}\\
  &\quad\Longleftrightarrow\quad \varphi\in\Aut(\mathbb D)\\
  &\quad\Longleftrightarrow\quad |\varphi'(0)|=1-|\varphi(0)|^2.
\end{align*}
In this case $C_\varphi^{-1}=C_{\varphi^{-1}}$ and
$\ind C_\varphi=0$. If $\varphi$ is not an automorphism, then
the range of $C_\varphi$ has infinite algebraic codimension
in $\BMOA$.
\end{corollary}

Taking instead $\varphi(z)=z$ and applying
Theorem~\ref{thm:fredholm} to the multiplier $u-\lambda$ gives
the Fredholm essential spectrum of $M_u$ and the index of
$M_u-\lambda I$ outside this spectrum. In connection with the
index formula below, we also mention the work of Virtanen
\cite[Section~3.7]{Virtanen} on Fredholm Toeplitz operators on
$\BMOA$ with continuous symbols of vanishing logarithmic
mean oscillation.

\begin{corollary}\label{cor:spectrum}
Let $u$ be a pointwise multiplier of $\BMOA$. Write
$\sigma_{\mathrm{ess}}(T)=\{\lambda\in\mathbb C:
T-\lambda I\text{ is not Fredholm}\}$ for the Fredholm
essential spectrum. Then the Fredholm essential spectrum
of $M_u$ on $\BMOA$ is given by
\begin{equation}\label{eq:spectrum}
  \sigma_{\mathrm{ess}}(M_u)
    =\bigcap_{0<r<1}
        \overline{\{u(z):r<|z|<1\}}.
\end{equation}
For $\lambda\notin\sigma_{\mathrm{ess}}(M_u)$, the index of
$M_u-\lambda I$ is minus the number of zeros of $u-\lambda$
in $\mathbb D$, counted with multiplicity.
\end{corollary}

We next consider whether the closed-range assumption in the
definition of a Fredholm operator can be replaced by a weaker
condition involving the range. Closed-range composition
operators on $\BMOA$ have been studied by Yoneda
\cite{YonedaClosed} and Erdem and Tjani \cite{ErdemTjani}.
Here we are concerned not with the closedness of the range
itself, but with the codimension of its norm closure. For
bounded weighted composition operators on $\BMOA$, it turns
out that finite codimension of the norm closure already
implies Fredholmness.

\begin{theorem}\label{thm:closure}
Let $W_{u,\varphi}$ be bounded on $\BMOA$. Then the norm closure
of $\ran W_{u,\varphi}$ has finite codimension in $\BMOA$ if and
only if $W_{u,\varphi}$ is Fredholm. In particular,
$W_{u,\varphi}$ has norm-dense range if and only if it is
invertible.
\end{theorem}

The proof of Theorem~\ref{thm:closure} requires a different
argument, since the finite-codimension assumption is imposed
only on the closure of the range. The main ingredient is an
interpolation property of $\BMOA$: every sequence tending to
the unit circle admits a subsequence along which bounded
sequences can be interpolated by logarithmically normalized
values of $\BMOA$ functions. The general interpolation problem
for $\BMOA$ on $H^\infty$-interpolating sequences was studied
by Sundberg \cite{Sundberg}. For our purposes, the subsequence
interpolation result in Lemma~\ref{lem:trace}, obtained through
an $L^1$ estimate for Cauchy kernels, suffices. This lemma
allows us to pass to the quotient $\ell^\infty/c_0$, where
the images of the non-Fredholm operators arising from a
failure of surjectivity of the symbol or of the boundary
lower bound on the weight are at most one-dimensional.
The argument uses norm closure throughout and does not
assume that normalized evaluations converge weak$^*$ to zero.

\section{Preliminaries}

All dual spaces are taken to consist of continuous
complex-linear functionals, and $T^*$ denotes the Banach
adjoint. We use the $H^2$ norm with respect to normalized arc length
on $\partial\mathbb D$. Thus, if $f(z)=\sum_{n=0}^\infty a_nz^n$,
then
\[
  \|f\|_{H^2}^2=\sum_{n=0}^\infty |a_n|^2.
\]
Taking $a=0$ in \eqref{eq:norm}, we see that
$\|f\|_{H^2}\leq\|f\|_{\BMOA}$. In particular, for each
$a\in\mathbb D$ and each nonnegative integer $j$, the functional
$f\mapsto f^{(j)}(a)$ is continuous on $\BMOA$.

\begin{lemma}\label{lem:composition}
Every holomorphic self-map $\varphi$ of $\mathbb D$ induces
a bounded composition operator on $\BMOA$. Moreover,
\[
  \|f\circ\varphi\|_*\leq\|f\|_*,
  \qquad f\in\BMOA.
\]
If $\varphi\in\Aut(\mathbb D)$, then $C_\varphi$ is invertible
with inverse $C_{\varphi^{-1}}$.
\end{lemma}

\begin{proof}
For each $a\in\mathbb D$, the map
$\sigma_{\varphi(a)}\circ\varphi\circ\sigma_a$ is a
holomorphic self-map of $\mathbb D$ fixing the origin.
Since $\sigma_{\varphi(a)}$ is an involution, Littlewood's
subordination principle \cite[Theorem~1.7]{Duren} gives
\[
  \|f\circ\varphi\circ\sigma_a-f(\varphi(a))\|_{H^2}
  \leq
  \|f\circ\sigma_{\varphi(a)}-f(\varphi(a))\|_{H^2}.
\]
Taking the supremum over $a\in\mathbb D$, we obtain
$\|f\circ\varphi\|_*\leq\|f\|_*$. Also, the point-evaluation
estimate on $H^2$ gives
\[
  |f(\varphi(0))|
  \leq\frac{\|f\|_{H^2}}{(1-|\varphi(0)|^2)^{1/2}}
  \leq\frac{\|f\|_{\BMOA}}{(1-|\varphi(0)|^2)^{1/2}}.
\]
Hence $C_\varphi$ is bounded on $\BMOA$. If $\varphi$ is
an automorphism, then $C_{\varphi^{-1}}$ is also bounded,
and
\[
  C_\varphi C_{\varphi^{-1}}
  =C_{\varphi^{-1}}C_\varphi=I.
\]
\end{proof}

We next collect some properties of point evaluations and
the logarithmic functions associated with them.

\begin{lemma}\label{lem:evaluation}
For $a\in\mathbb D$, let $\delta_a(f)=f(a)$ and set
\[
  \Lambda_a
    =\frac{\delta_a}{\log\frac{2}{1-|a|^2}},
  \qquad
  L_a(z)=\log 2-\log(1-\overline a z).
\]
The map $a\mapsto\delta_a$ is continuous from $\mathbb D$
into $\BMOA^*$ with respect to the norm topology, and
\[
  \sup_{a\in\mathbb D}\|\Lambda_a\|<\infty.
\]
Each $L_a$ belongs to $H^\infty$, and
\begin{equation}\label{eq:tests}
  \sup_{a\in\mathbb D}\|L_a\|_{\BMOA}<\infty,
  \qquad
  \Lambda_a(L_a)=1.
\end{equation}
If $(a_n)$ is a sequence in $\mathbb D$ with $|a_n|\to1$,
then $(\Lambda_{a_n})$ has no norm-convergent subsequence
in $\BMOA^*$.
\end{lemma}

\begin{proof}
Since
\[
  (f\circ\sigma_a)'(0)=-(1-|a|^2)f'(a),
\]
the definition of $\|\cdot\|_*$ gives
\begin{equation}\label{eq:bloch}
  (1-|a|^2)|f'(a)|\leq\|f\|_*,
  \qquad a\in\mathbb D.
\end{equation}
For $|a|,|b|\leq r<1$, integration along the line segment
joining $a$ and $b$ yields
\[
  \|\delta_a-\delta_b\|
  \leq\frac{|a-b|}{1-r^2},
\]
which proves the norm continuity of $a\mapsto\delta_a$.
Integrating \eqref{eq:bloch} along the radius from $0$
to $a$, we obtain
\begin{equation}\label{eq:growth}
  |f(a)|
  \leq |f(0)|+\frac{\|f\|_*}{2}
       \log\frac{1+|a|}{1-|a|}
  \leq C\|f\|_{\BMOA}\log\frac{2}{1-|a|^2},
\end{equation}
where $C$ is an absolute constant. Thus the functionals
$\Lambda_a$ are uniformly bounded.

In the definition of $L_a$, we use the principal branch
of the logarithm. Since $1-\overline a z$ lies in the right
half-plane and
\[
  1-|a|\leq |1-\overline a z|\leq1+|a|,
  \qquad z\in\mathbb D,
\]
we have $L_a\in H^\infty$. Moreover,
$L_a(0)=\log 2$ and
$\|\operatorname{Im}L_a\|_\infty\leq\pi/2$.

Recall that every holomorphic function $F$ with bounded
imaginary part belongs to $\BMOA$. Indeed, for
$b\in\mathbb D$, put $h=F\circ\sigma_b-F(b)$. Since $h(0)=0$,
the mean value property gives
\[
  \int_0^{2\pi}h(re^{it})^2\,\frac{dt}{2\pi}=0,
  \qquad 0<r<1.
\]
Using the identity
$|h|^2-\operatorname{Re}(h^2)=2|\operatorname{Im}h|^2$,
we obtain
\begin{align*}
  \|h\|_{H^2}^2
    =2\sup_{0<r<1}\int_0^{2\pi}
        |\operatorname{Im}h(re^{it})|^2\,\frac{dt}{2\pi} \leq8\|\operatorname{Im}F\|_\infty^2.
\end{align*}
Consequently,
\[
  \|F\|_*\leq2\sqrt{2}\|\operatorname{Im}F\|_\infty.
\]
Applying this estimate to $L_a$ gives the uniform bound
in \eqref{eq:tests}. The equality $\Lambda_a(L_a)=1$
follows directly from the definition of $L_a$.

Finally, suppose that a subsequence $(\Lambda_{a_{n_j}})$
converges in norm to some $\Lambda\in\BMOA^*$. Since
$|a_n|\to1$, we have $\Lambda_{a_n}(f)\to0$ for every
$f\in H^\infty$. Hence $\Lambda$ vanishes on $H^\infty$.
In particular, $\Lambda(L_{a_{n_j}})=0$ for every $j$,
and therefore
\[
  1
  =\bigl|(\Lambda_{a_{n_j}}-\Lambda)(L_{a_{n_j}})\bigr|
  \leq
  \|\Lambda_{a_{n_j}}-\Lambda\|\,
  \|L_{a_{n_j}}\|_{\BMOA}.
\]
This contradicts \eqref{eq:tests} and the assumed norm
convergence.
\end{proof}

\begin{remark}
The normalized point evaluations need not converge to zero
in the weak$^*$ topology of $\BMOA^*$. Indeed, the function
\[
  F(z)=\log 2-\log(1-z)
\]
belongs to $\BMOA$ by the bounded imaginary-part estimate
in the proof of Lemma~\ref{lem:evaluation}, whereas
\[
  \Lambda_r(F)
  =\frac{\log\frac{2}{1-r}}{\log\frac{2}{1-r^2}}
  \longrightarrow1
  \qquad\text{as }r\to1^-.
\]
Since the functionals $\Lambda_r$ are uniformly bounded
and $\Lambda_r(P)\to0$ for every polynomial $P$, it follows
that the polynomials are not norm dense in $\BMOA$.
\end{remark}

For completeness, we include a proof of the classical
multiplier characterization in the norm \eqref{eq:norm}.

\begin{lemma}\label{lem:multiplier}
Let $u$ be holomorphic on $\mathbb D$. Then $M_u$ is bounded
on $\BMOA$ if and only if $u\in H^\infty$ and
\eqref{eq:multiplier} holds. If, in addition,
$\inf_{z\in\mathbb D}|u(z)|>0$, then $M_{1/u}$ is also
bounded on $\BMOA$.
\end{lemma}

\begin{proof}
Suppose first that $M_u$ is bounded on $\BMOA$. Since
\[
  M_u^*\delta_a=u(a)\delta_a
\]
and $\delta_a\ne0$, we have $|u(a)|\leq\|M_u\|$ for every
$a\in\mathbb D$. Thus $u\in H^\infty$.

For $f\in\BMOA$ and $a\in\mathbb D$, we have
\begin{equation}\label{eq:product}
\begin{aligned}
  (uf)\circ\sigma_a-u(a)f(a)
    &=(u\circ\sigma_a)(f\circ\sigma_a-f(a)) +f(a)(u\circ\sigma_a-u(a)).
\end{aligned}
\end{equation}
Taking $f=L_a$ in \eqref{eq:product} and using
$L_a(a)=\log\frac{2}{1-|a|^2}$, we obtain
\[
  \log\frac{2}{1-|a|^2}\,
  \|u\circ\sigma_a-u(a)\|_{H^2}
  \leq
  \|M_uL_a\|_*+\|u\|_\infty\|L_a\|_*.
\]
The right-hand side is uniformly bounded in $a$ by
\eqref{eq:tests}. This proves \eqref{eq:multiplier}.

Conversely, suppose that $u\in H^\infty$ and
\eqref{eq:multiplier} holds. By \eqref{eq:product},
\[
  \|(uf)\circ\sigma_a-u(a)f(a)\|_{H^2}
  \leq\|u\|_\infty\|f\|_*
       +|f(a)|\,\|u\circ\sigma_a-u(a)\|_{H^2}.
\]
It follows from \eqref{eq:growth} and
\eqref{eq:multiplier} that the right-hand side is bounded
by a constant times $\|f\|_{\BMOA}$, uniformly in
$a\in\mathbb D$. Together with
$|u(0)f(0)|\leq\|u\|_\infty|f(0)|$, this proves the
boundedness of $M_u$.

Finally, if $|u|\geq c>0$ on $\mathbb D$, then
$1/u\in H^\infty$ and
\[
  \left|\frac{1}{u(\sigma_a(z))}-\frac{1}{u(a)}\right|
  \leq c^{-2}|u(\sigma_a(z))-u(a)|.
\]
Thus $1/u$ satisfies \eqref{eq:multiplier}, and the
boundedness of $M_{1/u}$ follows from the first part.
\end{proof}

We shall also need the following division property for
finite Blaschke products.

\begin{lemma}\label{lem:division}
Let $B$ be a finite Blaschke product, possibly a unimodular
constant. Then $B$ is a pointwise multiplier of $\BMOA$.
If $f\in\BMOA$ and $f/B$ extends holomorphically to
$\mathbb D$, then $f/B\in\BMOA$ and
\[
  \|f/B\|_{\BMOA}\leq C_B\|f\|_{\BMOA},
\]
where $C_B$ depends only on $B$.
\end{lemma}

\begin{proof}
Since $B$ extends holomorphically to a neighborhood of
$\overline{\mathbb D}$, we have $B'\in H^\infty$. Hence
\begin{equation}\label{eq:Bosc}
  \|B\circ\sigma_a-B(a)\|_{H^2}
  \leq\|B'\|_\infty\|\sigma_a-a\|_{H^2}
  =\|B'\|_\infty(1-|a|^2)^{1/2},
\end{equation}
where the equality follows from the fact that $\sigma_a$
is inner and $\sigma_a(0)=a$. Since
\[
  \sup_{a\in\mathbb D}
    (1-|a|^2)^{1/2}\log\frac{2}{1-|a|^2}<\infty,
\]
Lemma~\ref{lem:multiplier} shows that $B$ is a multiplier
of $\BMOA$.

Now write $f=Bg$, where $g$ is holomorphic on $\mathbb D$.
As $|B(re^{it})|\to1$ uniformly in $t$ when $r\to1^-$,
comparison of the radial $L^2$ means of $f$ and $g$ gives
$g\in H^2$ and
\[
  \|g\|_{H^2}=\|f\|_{H^2}.
\]
For each $a\in\mathbb D$, both $g\circ\sigma_a$ and
$g\circ\sigma_a-g(a)$ belong to $H^2$ by the boundedness of
composition by disk automorphisms on $H^2$. Multiplication by the inner function
$B\circ\sigma_a$ is isometric on $H^2$. Using
\[
  (B\circ\sigma_a)(g\circ\sigma_a-g(a))
  =f\circ\sigma_a-f(a)
   -g(a)(B\circ\sigma_a-B(a)),
\]
we obtain from \eqref{eq:Bosc} that
\begin{align*}
  \|g\circ\sigma_a-g(a)\|_{H^2}
    &\leq\|f\|_*+
       |g(a)|\,\|B'\|_\infty(1-|a|^2)^{1/2}\\
    &\leq\|f\|_*+\|B'\|_\infty\|g\|_{H^2}\\
    &=\|f\|_*+\|B'\|_\infty\|f\|_{H^2},
\end{align*}
where the second inequality follows from the
point-evaluation estimate on $H^2$. Taking the supremum
over $a\in\mathbb D$ and using
$|g(0)|\leq\|f\|_{H^2}$, we conclude that
\[
  \|g\|_{\BMOA}
  \leq(2+\|B'\|_\infty)\|f\|_{\BMOA}.
\]
\end{proof}

We conclude this section with two elementary facts about
operators on Banach spaces.

\begin{lemma}\label{lem:fredholm}
Let $T$ be a Fredholm operator on a Banach space $X$.
If $(\ell_n)$ is a bounded sequence in $X^*$ and
$(T^*\ell_n)$ converges in norm, then $(\ell_n)$ has
a norm-convergent subsequence.

Moreover, a bounded linear operator between Banach spaces
whose range has finite algebraic codimension has closed
range.
\end{lemma}

\begin{proof}
Since $T$ is Fredholm, there exist closed subspaces
$X_0$ and $E$ of $X$, with $E$ finite-dimensional, such that
\[
  X=\ker T\oplus X_0,
  \qquad
  X=\ran T\oplus E.
\]
The restriction $T|_{X_0}:X_0\to\ran T$ has a bounded
inverse. Extending this inverse by zero on $E$, we obtain
a bounded operator $S:X\to X$ satisfying
$TS=I-P$, where $P$ is the projection onto $E$ along
$\ran T$. Passing to adjoints gives
\[
  \ell_n=S^*T^*\ell_n+P^*\ell_n.
\]
The first sequence on the right converges in norm by
hypothesis, while the second has a norm-convergent
subsequence because $P^*$ has finite rank and $(\ell_n)$
is bounded.

For the second assertion, let $X$ and $Y$ be Banach spaces,
let $T:X\to Y$ be bounded, and suppose that $\ran T$ has
finite algebraic codimension in $Y$. Choose a finite-dimensional algebraic complement
$E$ of $\ran T$ in $Y$. The map
\[
  A:(X/\ker T)\oplus E\longrightarrow Y,
  \qquad A([x],e)=Tx+e,
\]
is a bounded linear bijection between Banach spaces.
By the bounded inverse theorem, $A$ is an isomorphism.
Since $(X/\ker T)\oplus\{0\}$ is closed, so is its image
under $A$, which is precisely $\ran T$.
\end{proof}

\section{Proofs of the main results}

\begin{proof}[Proof of Theorem~\ref{thm:fredholm}]
Suppose first that $W_{u,\varphi}$ is Fredholm on $\BMOA$.
Since $\BMOA$ is infinite-dimensional, the range of
$W_{u,\varphi}$ cannot have dimension at most one.
In particular, $u\not\equiv0$ and $\varphi$ is nonconstant.

We first show that $\varphi$ is injective. Suppose otherwise.
Choose distinct points $z_0,w_0\in\mathbb D$ such that
$\varphi(z_0)=\varphi(w_0)$, and let $U$ and $V$ be disjoint
open neighborhoods of $z_0$ and $w_0$, respectively.
By the open mapping theorem, $\varphi(U)\cap\varphi(V)$
is a nonempty open set. Given any positive integer $m$,
choose distinct points
\[
  \xi_1,\ldots,\xi_m
  \in\varphi(U)\cap\varphi(V)
\]
outside the countable set $\{\varphi(z):u(z)=0\}$.
For each $j$, choose $z_j\in U$ and $w_j\in V$ such that
\[
  \varphi(z_j)=\varphi(w_j)=\xi_j.
\]
The points $z_1,w_1,\ldots,z_m,w_m$ are pairwise distinct,
and $u(z_j)u(w_j)\ne0$ for every $j$.

Consider the linear map $A_m:\BMOA\to\mathbb C^m$ given by
\[
  A_mg=
  \left(
    \frac{g(z_j)}{u(z_j)}-\frac{g(w_j)}{u(w_j)}
  \right)_{j=1}^m.
\]
By the continuity of point evaluations and polynomial
interpolation, $A_m$ is a bounded surjection. Moreover,
\[
  A_m(W_{u,\varphi}f)=0,
  \qquad f\in\BMOA,
\]
because $\varphi(z_j)=\varphi(w_j)$ for every $j$.
Thus
\[
  \ran W_{u,\varphi}\subseteq\ker A_m,
\]
and consequently
\[
  \operatorname{codim}\ran W_{u,\varphi}\geq m.
\]
Since $m$ is arbitrary, this contradicts the Fredholmness
of $W_{u,\varphi}$. Hence $\varphi$ is injective.

We next prove that $\varphi$ is surjective. If
$\varphi(\mathbb D)\ne\mathbb D$, then there exists a point
\[
  w_0\in\partial\varphi(\mathbb D)\cap\mathbb D.
\]
Choose a sequence $(z_n)$ in $\mathbb D$ such that
$\varphi(z_n)\to w_0$. Necessarily $|z_n|\to1$, for
otherwise some subsequence would converge to a point
$z\in\mathbb D$, giving $\varphi(z)=w_0$, contrary to
the openness of $\varphi(\mathbb D)$.

On the Banach dual, we have
\begin{equation}\label{eq:adjoint}
  W_{u,\varphi}^*\Lambda_{z_n}
  =\Lambda_{z_n}(u)\,\delta_{\varphi(z_n)}.
\end{equation}
Since $u=W_{u,\varphi}1\in\BMOA$, Lemma~\ref{lem:evaluation}
shows that the sequence $(\Lambda_{z_n}(u))$ is bounded.
The same lemma gives
\[
  \delta_{\varphi(z_n)}\longrightarrow\delta_{w_0}
  \quad\text{in }\BMOA^*.
\]
Passing to a subsequence along which $\Lambda_{z_n}(u)$
converges, we see from \eqref{eq:adjoint} that
$(W_{u,\varphi}^*\Lambda_{z_n})$ converges in norm.
Since $(\Lambda_{z_n})$ is bounded, Lemma~\ref{lem:fredholm}
implies that it has a norm-convergent subsequence.
This contradicts Lemma~\ref{lem:evaluation}, as $|z_n|\to1$.
Therefore $\varphi$ is surjective, and hence
$\varphi\in\Aut(\mathbb D)$.

By Lemma~\ref{lem:composition}, $C_{\varphi^{-1}}$ is
bounded and invertible on $\BMOA$. It follows that
\[
  M_u=W_{u,\varphi}C_{\varphi^{-1}}
\]
is Fredholm. In particular, $M_u$ is bounded, so
Lemma~\ref{lem:multiplier} gives condition {\rm(2)}.

If \eqref{eq:annulus} fails, there exists a sequence
$(z_n)$ in $\mathbb D$ such that $|z_n|\to1$ and
$u(z_n)\to0$. Since
\[
  M_u^*\Lambda_{z_n}=u(z_n)\Lambda_{z_n}
\]
and the normalized evaluations are uniformly bounded,
we have
\[
  \|M_u^*\Lambda_{z_n}\|\longrightarrow0.
\]
Applying Lemma~\ref{lem:fredholm} to $M_u$, we again obtain
a norm-convergent subsequence of $(\Lambda_{z_n})$,
contrary to Lemma~\ref{lem:evaluation}.
This proves the necessity of conditions {\rm(1)}--{\rm(3)}.

Conversely, suppose that conditions {\rm(1)}--{\rm(3)}
hold. If $W_{u,\varphi}$ is assumed to be bounded,
condition {\rm(2)} already follows from condition {\rm(1)}
and the identity
$M_u=W_{u,\varphi}C_{\varphi^{-1}}$.
In either case, $u$ is a pointwise multiplier of $\BMOA$.

By \eqref{eq:annulus}, there exist $0<r<1$ and $c>0$
such that
\[
  |u(z)|\geq c,\qquad r<|z|<1.
\]
All the zeros of $u$ therefore lie in the compact disk
$\{|z|\leq r\}$. Since $u\not\equiv0$, there are only
finitely many of them. Let $a_1,\ldots,a_k$ be the distinct
zeros, with respective multiplicities $m_1,\ldots,m_k$,
and set
\[
  B=\prod_{i=1}^k \sigma_{a_i}^{m_i},
\]
with the convention that $B=1$ if $u$ has no zeros.

Write $u=Bv$, where $v$ is holomorphic and zero-free
on $\mathbb D$. For every $f\in\BMOA$,
Lemma~\ref{lem:division} gives
\[
  \|vf\|_{\BMOA}
  \leq C_B\|uf\|_{\BMOA}
  \leq C_B\|M_u\|\,\|f\|_{\BMOA}.
\]
Thus $v$ is a multiplier of $\BMOA$. Since $|B|\leq1$,
we have
\[
  |v(z)|\geq|u(z)|\geq c,
  \qquad r<|z|<1.
\]
On the other hand, $v$ is continuous and zero-free on
$\{|z|\leq r\}$, and hence has a positive minimum modulus
there. Consequently,
\[
  \inf_{z\in\mathbb D}|v(z)|>0.
\]
By Lemma~\ref{lem:multiplier}, $1/v$ is also a multiplier,
so $M_v$ is invertible on $\BMOA$ with inverse $M_{1/v}$.

Since
\[
  W_{u,\varphi}=M_BM_vC_\varphi
\]
and both $M_v$ and $C_\varphi$ are invertible, we obtain
\[
  \ran W_{u,\varphi}=B\,\BMOA,
  \qquad
  \ker W_{u,\varphi}=\{0\}.
\]
By Lemma~\ref{lem:division},
\[
  B\,\BMOA
  =
  \bigl\{
    g\in\BMOA:
    g^{(j)}(a_i)=0,\ 
    1\leq i\leq k,\ 0\leq j<m_i
  \bigr\}.
\]
Put $N=\sum_{i=1}^k m_i$. The map
\[
  J:\BMOA\longrightarrow\mathbb C^N,
  \qquad
  Jg=\bigl(g^{(j)}(a_i)\bigr)_{
       1\leq i\leq k,\ 0\leq j<m_i},
\]
is continuous by the continuity of derivative evaluations.
Hermite interpolation shows that $J$ is surjective.
Since $\ran W_{u,\varphi}=\ker J$, the range is closed
and has codimension $N$. When $N=0$, the range is all of
$\BMOA$.

Thus $W_{u,\varphi}$ is Fredholm and
\[
  \ind W_{u,\varphi}
  =-\sum_{i=1}^k m_i.
\]
This also proves \eqref{eq:kernel}--\eqref{eq:index}.
\end{proof}

\begin{proof}[Proof of Corollary~\ref{cor:invertible}]
Clearly, {\rm(1)} implies both {\rm(2)} and {\rm(4)}.

Suppose that {\rm(2)} holds. Since $W_{u,\varphi}$ is
surjective and $\BMOA$ is infinite-dimensional, we have
$u\not\equiv0$ and $\varphi$ is nonconstant.
If $W_{u,\varphi}f=0$, then $f\circ\varphi$ vanishes
on the nonempty open set on which $u$ is nonzero.
By the identity theorem, $f\circ\varphi\equiv0$.
Since $\varphi$ is nonconstant, the open mapping theorem
and the identity theorem give $f\equiv0$.
Thus $W_{u,\varphi}$ is injective, and its inverse is
bounded by the bounded inverse theorem.
This proves {\rm(1)}.

Suppose next that {\rm(4)} holds. By
Theorem~\ref{thm:fredholm}, $\varphi$ is an automorphism
and $u$ satisfies the multiplier condition and
\eqref{eq:annulus}. Since $\ind W_{u,\varphi}=0$,
the index formula \eqref{eq:index} shows that $u$ has
no zeros in $\mathbb D$. Combining \eqref{eq:annulus}
with the positive minimum modulus of $u$ on a suitable
compact disk, we obtain
\[
  \inf_{z\in\mathbb D}|u(z)|>0.
\]
Hence {\rm(3)} holds.

Finally, suppose that {\rm(3)} holds.
Lemma~\ref{lem:multiplier} shows that both $u$ and $1/u$
are multipliers of $\BMOA$, while
Lemma~\ref{lem:composition} gives the invertibility of
$C_\varphi$. Thus both factors in
$W_{u,\varphi}=M_uC_\varphi$ are invertible, and
\[
  W_{u,\varphi}^{-1}
  =C_{\varphi^{-1}}M_{1/u}.
\]
In particular,
\[
  W_{u,\varphi}^{-1}f
  =\frac{f\circ\varphi^{-1}}{u\circ\varphi^{-1}},
\]
which proves {\rm(1)} and \eqref{eq:inverse}.

If $W_{u,\varphi}$ is already bounded and
$\varphi\in\Aut(\mathbb D)$, then
$M_u=W_{u,\varphi}C_{\varphi^{-1}}$ is bounded.
The multiplier condition in {\rm(3)} is therefore
automatic.
\end{proof}

\begin{proof}[Proof of Corollary~\ref{cor:unweighted}]
Taking $u\equiv1$ in Theorem~\ref{thm:fredholm}, we see
that $C_\varphi$ is Fredholm if and only if
$\varphi\in\Aut(\mathbb D)$. In this case,
$\ind C_\varphi=0$, and Lemma~\ref{lem:composition} gives
\[
  C_\varphi^{-1}=C_{\varphi^{-1}}.
\]
Conversely, every bounded invertible operator is Fredholm.

To obtain the derivative criterion, apply the Schwarz
lemma to
$
  \psi=\sigma_{\varphi(0)}\circ\varphi.
$
Since $\psi(0)=0$ and
\[
  |\psi'(0)|
  =\frac{|\varphi'(0)|}{1-|\varphi(0)|^2},
\]
the equality
$|\varphi'(0)|=1-|\varphi(0)|^2$ holds if and only if
$\psi$ is a rotation, or equivalently,
$\varphi\in\Aut(\mathbb D)$.

It remains to consider the algebraic codimension of the
range when $\varphi$ is not an automorphism.
If $\varphi$ is constant, then $\ran C_\varphi$ consists
of the constant functions and has infinite codimension.
If $\varphi$ is nonconstant, then $C_\varphi$ is injective
by the identity theorem. Were its range of finite
algebraic codimension, Lemma~\ref{lem:fredholm} would
imply that the range is closed. Consequently,
$C_\varphi$ would be Fredholm, contrary to the criterion
just established.
\end{proof}

\begin{proof}[Proof of Corollary~\ref{cor:spectrum}]
For each $\lambda\in\mathbb C$, the function $u-\lambda$
is a multiplier of $\BMOA$, and
\[
  M_u-\lambda I=M_{u-\lambda}.
\]
By Theorem~\ref{thm:fredholm}, applied with
$\varphi(z)=z$, the operator $M_u-\lambda I$ is Fredholm
if and only if
\[
  \liminf_{|z|\to1}|u(z)-\lambda|>0.
\]
Thus $\lambda\in\sigma_{\mathrm{ess}}(M_u)$ if and only
if there exists a sequence $(z_n)$ in $\mathbb D$ such
that
\[
  |z_n|\to1,
  \qquad u(z_n)\to\lambda.
\]
The set of all such $\lambda$ is precisely
\[
  \bigcap_{0<r<1}
    \overline{\{u(z):r<|z|<1\}},
\]
which proves \eqref{eq:spectrum}. If
$\lambda\notin\sigma_{\mathrm{ess}}(M_u)$,
the index formula follows from \eqref{eq:index}
applied to $u-\lambda$.
\end{proof}

We now turn to the proof of Theorem~\ref{thm:closure}.
The following interpolation lemma will be used to treat
the case in which only the norm closure of the range
is assumed to have finite codimension.

\begin{lemma}\label{lem:trace}
Let $(a_n)$ be a sequence in $\mathbb D$ such that
$|a_n|\to1$. Then there exists a subsequence $(a_{n_j})$
for which the map
\[
  \mathcal T:\BMOA\longrightarrow\ell^\infty,
  \qquad
  \mathcal T f=
  \bigl(\Lambda_{a_{n_j}}(f)\bigr)_{j\geq1},
\]
is bounded and surjective. Moreover, there is an absolute
constant $C>0$ such that every $(v_j)\in\ell^\infty$ admits
an interpolant $f\in\BMOA$ with
$\mathcal T f=(v_j)$ and
$\|f\|_{\BMOA}\leq C\|(v_j)\|_{\ell^\infty}$.
\end{lemma}

\begin{proof}
Passing to a subsequence, we may assume that
$a_n\to\zeta_0$ for some $\zeta_0\in\partial\mathbb D$.
Let $dm$ denote normalized arc-length measure on
$\partial\mathbb D$. For $a\in\mathbb D$, set
\[
  k_a(\zeta)=
  \frac{1}{
    (1-a\overline\zeta)\log\frac{2}{1-|a|^2}},
  \qquad \zeta\in\partial\mathbb D.
\]
We first establish two properties of these kernels.

There exists an absolute constant $c>0$ such that
\[
  \|k_a\|_{L^1(dm)}\geq c,
  \qquad |a|\geq\tfrac12.
\]
By rotational invariance, it suffices to consider
$a=r\in[1/2,1)$. Since
\[
  |1-re^{-it}|\leq1-r+|t|,
  \qquad |t|\leq1,
\]
we have
\begin{align*}
  \|k_r\|_{L^1(dm)}
  &\geq
    \frac{1}{\pi\log\frac{2}{1-r^2}}
    \int_0^1\frac{dt}{1-r+t}=\frac{\log\frac{2-r}{1-r}}
          {\pi\log\frac{2}{1-r^2}}
  \geq\frac{1}{2\pi}.
\end{align*}
Here the last inequality follows from
\[
  \log\frac{2-r}{1-r}\geq\log\frac1{1-r}
\]
and
\[
  \log\frac{2}{1-r^2}
  \leq2\log\frac1{1-r},
  \qquad r\geq\tfrac12.
\]

We also have
\[
  k_{a_n}\longrightarrow0
  \quad\text{uniformly on }\partial\mathbb D\setminus I
\]
for every open arc $I$ containing $\zeta_0$. Indeed,
$|1-a_n\overline\zeta|=|\zeta-a_n|$ is bounded away
from zero on $\partial\mathbb D\setminus I$ for all
sufficiently large $n$, whereas
$\log\frac{2}{1-|a_n|^2}\to\infty$.

Fix $\varepsilon=c/8$ and an open arc $I_1$ containing
$\zeta_0$. We construct a subsequence $(a_{n_j})$ and
a decreasing sequence of open arcs $(I_j)$ containing
$\zeta_0$ as follows. Once $I_j$ has been chosen,
choose $n_j>n_{j-1}$ sufficiently large that
$|a_{n_j}|\geq1/2$ and
\[
  \int_{\partial\mathbb D\setminus I_j}
    |k_{a_{n_j}}|\,dm<\varepsilon.
\]
By absolute continuity of the integral, we may then
choose an open arc $I_{j+1}\subset I_j$ containing
$\zeta_0$ such that
\[
  \int_{I_{j+1}}|k_{a_{n_j}}|\,dm<\varepsilon.
\]
The sets
\[
  E_j=I_j\setminus I_{j+1}
\]
are pairwise disjoint and satisfy
\begin{equation}\label{eq:trace-mass}
  \int_{E_j}|k_{a_{n_j}}|\,dm
  \geq c-2\varepsilon,
  \qquad
  \int_{\partial\mathbb D\setminus E_j}
    |k_{a_{n_j}}|\,dm<2\varepsilon.
\end{equation}

Let $(b_j)$ be any finitely supported scalar sequence.
By the disjointness of the sets $E_j$ and
\eqref{eq:trace-mass},
\begin{align*}
  \left\|\sum_j b_jk_{a_{n_j}}\right\|_{L^1(dm)}
  &\geq
    \sum_i\int_{E_i}
      \left|\sum_j b_jk_{a_{n_j}}\right|\,dm\\
  &\geq
    \sum_j|b_j|\int_{E_j}|k_{a_{n_j}}|\,dm -
    \sum_j|b_j|\sum_{i\ne j}
      \int_{E_i}|k_{a_{n_j}}|\,dm\\
  &\geq(c-4\varepsilon)\sum_j|b_j|.
\end{align*}
In particular, the kernels $k_{a_{n_j}}$ are linearly
independent.

Given $(v_j)\in\ell^\infty$, define a linear functional
on the linear span of these kernels by
\[
  \mathcal F\left(\sum_j b_jk_{a_{n_j}}\right)
  =\sum_j b_jv_j.
\]
The preceding estimate gives
\[
  \left|
    \mathcal F\left(\sum_j b_jk_{a_{n_j}}\right)
  \right|
  \leq
  \frac{\|(v_j)\|_{\ell^\infty}}{c-4\varepsilon}
  \left\|\sum_j b_jk_{a_{n_j}}\right\|_{L^1(dm)}.
\]
Thus $\mathcal F$ is bounded. By the Hahn--Banach theorem
and the duality between $L^1$ and $L^\infty$, there exists
$h\in L^\infty(dm)$ with
$\|h\|_\infty\leq\|(v_j)\|_{\ell^\infty}/(c-4\varepsilon)$
such that
\[
  \int_{\partial\mathbb D}
    h(\zeta)k_{a_{n_j}}(\zeta)\,dm(\zeta)=v_j,
  \qquad j\geq1.
\]

Let
\[
  f(z)=\int_{\partial\mathbb D}
        \frac{h(\zeta)}{1-z\overline\zeta}\,dm(\zeta),
  \qquad z\in\mathbb D.
\]
We claim that $f\in\BMOA$. Suppose first that $h$ is
real-valued. Since
\[
  2\operatorname{Re}\frac{1}{1-z\overline\zeta}
  =1+\frac{1-|z|^2}{|\zeta-z|^2},
\]
we have
\[
  2\operatorname{Re}f(z)
  =\int_{\partial\mathbb D}h(\zeta)
    \left(1+\frac{1-|z|^2}{|\zeta-z|^2}\right)
    dm(\zeta).
\]
The Poisson kernel is nonnegative and has integral one,
so
\[
  \|\operatorname{Re}f\|_\infty
  \leq\|h\|_{L^\infty(dm)}.
\]
Applying the bounded imaginary-part estimate from the
proof of Lemma~\ref{lem:evaluation} to $if$, we obtain
$f\in\BMOA$. The general case follows by writing $h$
as the sum of its real part and $i$ times its imaginary
part and using the linearity of the Cauchy integral.

By the definitions of $f$ and $k_{a_{n_j}}$,
\[
  \Lambda_{a_{n_j}}(f)
  =\int_{\partial\mathbb D}
      h\,k_{a_{n_j}}\,dm
  =v_j,
  \qquad j\geq1.
\]
Hence $\mathcal T$ is surjective. The preceding estimate
for real-valued $h$, applied separately to its real and
imaginary parts, gives
$\|f\|_{\BMOA}\leq (1+4\sqrt{2})\|h\|_\infty$,
where $|f(0)|\leq\|h\|_\infty$ has also been used.
Together with the bound for $\|h\|_\infty$ and the choice
$\varepsilon=c/8$, this yields the asserted absolute
interpolation constant. The boundedness of $\mathcal T$
follows from the uniform boundedness of the normalized
evaluations in Lemma~\ref{lem:evaluation}.
\end{proof}

\begin{proof}[Proof of Theorem~\ref{thm:closure}]
If $W_{u,\varphi}$ is Fredholm, its range is closed
and has finite codimension.

Conversely, suppose that
\[
  Y=\overline{\ran W_{u,\varphi}}
\]
has finite codimension in $\BMOA$, where the closure
is taken in the norm topology. As in the proof of
Theorem~\ref{thm:fredholm}, the infinite-dimensionality
of $\BMOA$ implies that $u\not\equiv0$ and $\varphi$
is nonconstant. If $\varphi$ were not injective, the
polynomial interpolation argument used in that proof
would give, for every positive integer $m$, a bounded
surjection $A_m:\BMOA\to\mathbb C^m$ satisfying
\[
  \ran W_{u,\varphi}\subseteq\ker A_m.
\]
Since $\ker A_m$ is closed, we would also have
$Y\subseteq\ker A_m$, and hence
\[
  \operatorname{codim}Y\geq m.
\]
This contradicts the finite codimension of $Y$.
Thus $\varphi$ is injective.

Suppose that $\varphi$ is not surjective. As in the
proof of Theorem~\ref{thm:fredholm}, there exists a
sequence $(z_n)$ in $\mathbb D$ such that
\[
  |z_n|\to1,
  \qquad
  \varphi(z_n)\to w_0\in\mathbb D.
\]
Choose a subsequence $(z_{n_j})$ as in
Lemma~\ref{lem:trace}, and let
\[
  \mathcal T f=
  \bigl(\Lambda_{z_{n_j}}(f)\bigr)_{j\geq1}.
\]
Let $Q:\ell^\infty\to\ell^\infty/c_0$ be the canonical
quotient map, where $c_0$ denotes the space of scalar
sequences converging to zero. By Lemma~\ref{lem:trace},
the map
\[
  R=Q\mathcal T:\BMOA\longrightarrow\ell^\infty/c_0
\]
is bounded and surjective.

Since $u=W_{u,\varphi}1\in\BMOA$, the sequence
$(\Lambda_{z_{n_j}}(u))$ is bounded. For every
$f\in\BMOA$, we have
\begin{align*}
  \Lambda_{z_{n_j}}(W_{u,\varphi}f)
    -f(w_0)\Lambda_{z_{n_j}}(u) =
    \Lambda_{z_{n_j}}(u)
    \bigl(f(\varphi(z_{n_j}))-f(w_0)\bigr)
    \longrightarrow0.
\end{align*}
Consequently,
\[
  R(W_{u,\varphi}f)=f(w_0)R(u),
  \qquad f\in\BMOA.
\]
It follows that
\[
  R(\ran W_{u,\varphi})\subseteq E,
  \qquad
  E=\operatorname{span}\{R(u)\}.
\]
Since $E$ is finite-dimensional and therefore closed,
the continuity of $R$ gives $R(Y)\subseteq E$.

The quotient $\ell^\infty/c_0$ is infinite-dimensional.
Indeed, the characteristic functions of pairwise disjoint
infinite subsets of $\mathbb N$ give linearly independent
classes in this quotient. Since $\dim E\leq1$, the space
$(\ell^\infty/c_0)/E$ is also infinite-dimensional.
The map $R$ induces a surjection
\[
  \widetilde R:
  \BMOA/Y\longrightarrow(\ell^\infty/c_0)/E,
  \qquad
  \widetilde R(f+Y)=R(f)+E.
\]
This is impossible because $\BMOA/Y$ is finite-dimensional.
Hence $\varphi$ is surjective, and therefore
$\varphi\in\Aut(\mathbb D)$.

Since $C_\varphi$ is bounded and invertible, the operator
$M_u=W_{u,\varphi}C_{\varphi^{-1}}$ is bounded and
\[
  \ran W_{u,\varphi}=\ran M_u.
\]
In particular, $Y=\overline{\ran M_u}$.

If \eqref{eq:annulus} fails, choose a sequence $(z_n)$
in $\mathbb D$ such that $|z_n|\to1$ and $u(z_n)\to0$.
Applying Lemma~\ref{lem:trace} to this sequence, we obtain
a subsequence $(z_{n_j})$ for which the corresponding
map
\[
  R=Q\mathcal T:\BMOA\longrightarrow\ell^\infty/c_0
\]
is again bounded and surjective. For every $f\in\BMOA$,
\[
  \Lambda_{z_{n_j}}(M_uf)
  =u(z_{n_j})\Lambda_{z_{n_j}}(f)
  \longrightarrow0,
\]
because $(\Lambda_{z_{n_j}}(f))$ is bounded.
Thus $R(M_uf)=0$ for every $f\in\BMOA$. By continuity,
$R$ vanishes on $Y$ and therefore induces a surjection
from $\BMOA/Y$ onto $\ell^\infty/c_0$, again contradicting
the finite codimension of $Y$.

We conclude that \eqref{eq:annulus} holds.
Since $W_{u,\varphi}$ is bounded and $\varphi$ is an
automorphism, Theorem~\ref{thm:fredholm} implies that
$W_{u,\varphi}$ is Fredholm.

Finally, if $W_{u,\varphi}$ has norm-dense range, then
$Y=\BMOA$. By what we have just proved, $W_{u,\varphi}$
is Fredholm, so its range is closed and hence equal
to $\BMOA$. Corollary~\ref{cor:invertible} now gives
invertibility. The converse is immediate.
\end{proof}

\section{Examples}

\begin{example} \label{ex:index}
Fix $b\in\mathbb D$ and a nonnegative integer $m$, and set
\[
  u(z)=(2+z)\sigma_b(z)^m.
\]
Let $\varphi\in\Aut(\mathbb D)$. Since $2+z$ is bounded and
\[
  \|(2+\sigma_a)-(2+a)\|_{H^2}
  =(1-|a|^2)^{1/2},
\]
Lemma~\ref{lem:multiplier} shows that $2+z$ is a multiplier
of $\BMOA$. By Lemma~\ref{lem:division}, so is $\sigma_b^m$,
and hence $u$ is a multiplier.

Moreover, $|2+z|\geq1$ on $\mathbb D$, and
$|\sigma_b(z)|\to1$ uniformly as $|z|\to1$. Thus
\eqref{eq:annulus} holds. If $m\geq1$, then $b$ is the only
zero of $u$ in $\mathbb D$ and has multiplicity $m$.
Theorem~\ref{thm:fredholm} therefore gives
\[
  \ran W_{u,\varphi}
  =\{g\in\BMOA:g^{(j)}(b)=0,\ 0\leq j<m\},
  \qquad
  \ind W_{u,\varphi}=-m.
\]
In particular, every nonpositive integer occurs as the
index of a Fredholm weighted composition operator on
$\BMOA$.

When $m=0$, the operator is invertible. For instance, if
$\varphi=\sigma_c$ for some $c\in\mathbb D$, then
\eqref{eq:inverse} gives
\[
  (W_{2+z,\sigma_c}^{-1}f)(z)
  =\frac{f(\sigma_c(z))}{2+\sigma_c(z)}.
\]
\end{example}

\begin{example} \label{ex:osc}
Let $\varphi\in\Aut(\mathbb D)$ and set
\[
  L(z)=\log(2e)-\log(1-z),
  \qquad
  u(z)=\exp(i\log L(z)),
\]
where both logarithms are taken on the principal branch.
Since $\operatorname{Re}L(z)>1$ on $\mathbb D$, we have
\[
  e^{-\pi/2}\leq|u(z)|\leq e^{\pi/2},
  \qquad z\in\mathbb D.
\]
On the other hand, $L(r)$ is positive and
$\log L(r)\to\infty$ as $r\to1^-$. As $\log L(r)$ is
continuous and strictly increasing, $u(r)$ has no limit
as $r\to1^-$.

We show that $u$ satisfies \eqref{eq:multiplier}.
For $v$ in the right half-plane, write
$v^i=\exp(i\log v)$. If $v$ and $w$ lie in the right
half-plane and $|w-v|<\operatorname{Re}v/2$, integration
along the segment joining $v$ and $w$ gives
\[
  |w^i-v^i|
  \leq\frac{2e^{\pi/2}}{\operatorname{Re}v}|w-v|.
\]
If $|w-v|\geq\operatorname{Re}v/2$, the same estimate,
with a larger constant, follows from
$|w^i-v^i|\leq2e^{\pi/2}$. Thus, in either case,
\[
  |w^i-v^i|
  \leq C\frac{|w-v|}{\operatorname{Re}v}.
\]
Taking $v=L(a)$ and $w=L(\sigma_a(z))$, we obtain
\begin{equation}\label{eq:osc-reduction}
  \|u\circ\sigma_a-u(a)\|_{H^2}
  \leq\frac{C}{\operatorname{Re}L(a)}
       \|L\circ\sigma_a-L(a)\|_{H^2}.
\end{equation}

Put
\[
  \lambda_a=\frac{\overline a-1}{1-a}.
\]
Since
\[
  1-\sigma_a(z)
  =(1-a)\frac{1-\lambda_a z}{1-\overline a z},
\]
we have
\[
  L(\sigma_a(z))-L(a)
  =\log(1-\overline a z)-\log(1-\lambda_a z).
\]
Indeed, both sides are holomorphic on $\mathbb D$, have
the same derivative, and vanish at the origin.

Note that $|\lambda_a|=1$. Set
\[
  d_a=|\overline a-\lambda_a|
     =\frac{1-|a|^2}{|1-a|}.
\]
Since
\[
  |\overline a^{\,n}-\lambda_a^n|
  \leq\min\{nd_a,2\},
\]
comparison of Taylor coefficients yields
\begin{align*}
  \|L\circ\sigma_a-L(a)\|_{H^2}^2
  &=\sum_{n=1}^{\infty}
    \frac{|\overline a^{\,n}-\lambda_a^n|^2}{n^2}\\
  &\leq\sum_{n=1}^{\infty}
       \min\left\{d_a^2,\frac{4}{n^2}\right\}\\
  &\leq C d_a.
\end{align*}
The last inequality follows by splitting the sum at
$n=\lfloor1/d_a\rfloor$ when $0<d_a\leq1$; when
$d_a>1$, it follows from the convergence of
$\sum_{n\geq1}n^{-2}$.

Now
\[
  \operatorname{Re}L(a)=\log\frac{2e}{|1-a|}
\]
and
\[
  \log\frac{2}{1-|a|^2}
  =\operatorname{Re}L(a)-1-\log d_a.
\]
Since $\operatorname{Re}L(a)>1$, it follows that
\[
  \frac{\log\frac{2}{1-|a|^2}}{\operatorname{Re}L(a)}
  \leq1+\log^+\frac1{d_a},
\]
where $\log^+x=\max\{0,\log x\}$. Combining this with
\eqref{eq:osc-reduction} gives
\[
  \log\frac{2}{1-|a|^2}\,
  \|u\circ\sigma_a-u(a)\|_{H^2}
  \leq C\sqrt{d_a}\left(1+\log^+\frac1{d_a}\right).
\]
The right-hand side is uniformly bounded because
$0<d_a\leq2$. Thus $u$ is a multiplier of $\BMOA$.
Since $u$ is bounded away from zero on $\mathbb D$,
Corollary~\ref{cor:invertible} shows that $W_{u,\varphi}$
is invertible, although $u$ has no radial limit at $1$.
\end{example}

\begin{example} 
\label{ex:nonclosed}
Let $u(z)=1-z$ and $\varphi\in\Aut(\mathbb D)$.
Since $u\in H^\infty$ and
\[
  \|u\circ\sigma_a-u(a)\|_{H^2}
  =(1-|a|^2)^{1/2},
\]
Lemma~\ref{lem:multiplier} shows that $u$ is a multiplier
of $\BMOA$. Although $u$ has no zeros in $\mathbb D$,
it fails to satisfy \eqref{eq:annulus}.

We show that $W_{u,\varphi}$ has nonclosed range.
For $0<r<1$, set
\[
  f_r(z)=\frac{1-r}{1-rz}
        =\frac{1-r\sigma_r(z)}{1+r}.
\]
Since $\sigma_r$ is an involution,
\[
  f_r\circ\sigma_r(z)-f_r(r)
  =-\frac{r}{1+r}z.
\]
Consequently,
\[
  \|f_r\|_{\BMOA}
  \geq\|f_r\circ\sigma_r-f_r(r)\|_{H^2}
  =\frac{r}{1+r}.
\]
On the other hand, the inequality
\[
  |1-z|
  \leq|1-rz|+(1-r)|z|
  \leq2|1-rz|
\]
gives
\[
  \|(1-z)f_r\|_\infty\leq2(1-r).
\]
Using $\|g\|_{\BMOA}\leq3\|g\|_\infty$ for
$g\in H^\infty$, we obtain
\[
  \|M_{1-z}f_r\|_{\BMOA}
  \leq6(1-r)\longrightarrow0
  \qquad\text{as }r\to1^-.
\]
Thus $M_{1-z}$ is injective but not bounded below, and
hence its range is not closed.

Since $C_\varphi$ is invertible,
\[
  \ran W_{1-z,\varphi}=\ran M_{1-z}.
\]
It follows that $W_{1-z,\varphi}$ has nonclosed range.
By Theorem~\ref{thm:closure}, the norm closure of this
range has infinite codimension in $\BMOA$.
\end{example}

\begin{example} 
\label{ex:nonmult}
Consider the function
\[
  u(z)=2+\exp\left(-\frac{1+z}{1-z}\right).
\]
Since $(1+z)/(1-z)$ has positive real part on $\mathbb D$,
\[
  1\leq|u(z)|\leq3,
  \qquad z\in\mathbb D.
\]
In particular, $u$ is bounded and bounded away from zero.

For $t\in\mathbb R$, put
\[
  a_t=\frac{it}{2+it}.
\]
Then $a_t\in\mathbb D$ and
\[
  \frac{1+a_t}{1-a_t}=1+it.
\]
Differentiating $u$, we obtain
\[
  u'(z)
  =-\frac{2}{(1-z)^2}
     \exp\left(-\frac{1+z}{1-z}\right).
\]
Hence
\[
  (1-|a_t|^2)|u'(a_t)|
  =2e^{-1}\frac{1-|a_t|^2}{|1-a_t|^2}
  =2e^{-1}.
\]
By the first-coefficient estimate \eqref{eq:bloch},
\[
  \|u\circ\sigma_{a_t}-u(a_t)\|_{H^2}
  \geq(1-|a_t|^2)|u'(a_t)|
  =2e^{-1}.
\]
Since $|a_t|\to1$ as $|t|\to\infty$, we have
\[
  \log\frac{2}{1-|a_t|^2}\,
  \|u\circ\sigma_{a_t}-u(a_t)\|_{H^2}
  \longrightarrow\infty.
\]
Thus $u$ does not satisfy \eqref{eq:multiplier} and is
not a multiplier of $\BMOA$.

If $W_{u,\varphi}$ were bounded on $\BMOA$ for some
$\varphi\in\Aut(\mathbb D)$, then
\[
  M_u=W_{u,\varphi}C_{\varphi^{-1}}
\]
would also be bounded, a contradiction.
Hence the lower bound on $|u|$, even together with
$u\in H^\infty$, does not ensure boundedness of
$W_{u,\varphi}$.
\end{example}

\begin{example} 
\label{ex:square}
Let $\varphi(z)=z^2$. Then $C_\varphi$ is an isometry
on $\BMOA$ by \cite[Proposition~2.2]{LaitilaIsometries},
since $\varphi$ is inner and $\varphi(0)=0$.
We give a direct verification for the norm
\eqref{eq:norm}.

Fix $a\in\mathbb D$ and put $b=a^2$. The function
\[
  \psi=\sigma_b\circ\varphi\circ\sigma_a
\]
is a finite Blaschke product with $\psi(0)=0$.
Composition with such a function is isometric on $H^2$.
Indeed, the functions $\psi^n$, $n\geq0$, form an
orthonormal sequence in $H^2$, and the assertion follows
by the density of polynomials.

Since
\[
  (f\circ\varphi)\circ\sigma_a-f(b)
  =(f\circ\sigma_b-f(b))\circ\psi,
\]
we obtain
\[
  \|(f\circ\varphi)\circ\sigma_a-f(b)\|_{H^2}
  =\|f\circ\sigma_b-f(b)\|_{H^2}.
\]
Every $b\in\mathbb D$ is the square of some
$a\in\mathbb D$, so taking the supremum over $a$ gives
\[
  \|f\circ\varphi\|_*=\|f\|_*.
\]
Together with $(f\circ\varphi)(0)=f(0)$, this yields
\[
  \|C_\varphi f\|_{\BMOA}=\|f\|_{\BMOA}.
\]
Thus $C_\varphi$ has closed range.

Every function in $\ran C_\varphi$ has zero odd-order
Taylor coefficients. In particular, the continuous
linear functionals
\[
  g\longmapsto g^{(2n+1)}(0),
  \qquad n\geq0,
\]
annihilate $\ran C_\varphi$. These functionals are
linearly independent, as is seen by evaluating them
on the odd monomials. Hence $\ran C_\varphi$ has
infinite codimension in $\BMOA$.
\end{example}

\begin{example} 
\label{ex:dilation}
Let $\varphi(z)=rz$, where $0<r<1$. We show that
\[
  \overline{\ran C_\varphi}^{\,\|\cdot\|_{\BMOA}}
  =\VMOA.
\]
In fact, $C_\varphi$ is compact on $\BMOA$.

For $f(z)=\sum_{k=0}^{\infty}a_kz^k$, define the
finite-rank operator
\[
  P_{N,r}f(z)=\sum_{k=0}^{N}a_kr^kz^k.
\]
By the estimate $\|g\|_{\BMOA}\leq3\|g\|_\infty$
for $g\in H^\infty$ and the Cauchy--Schwarz inequality,
\begin{align*}
  \|C_\varphi f-P_{N,r}f\|_{\BMOA}
  &\leq3\sum_{k>N}|a_k|r^k\\
  &\leq3
       \left(\sum_{k>N}|a_k|^2\right)^{1/2}
       \left(\sum_{k>N}r^{2k}\right)^{1/2}\\
  &\leq\frac{3r^{N+1}}{(1-r^2)^{1/2}}
        \|f\|_{H^2}\\
  &\leq\frac{3r^{N+1}}{(1-r^2)^{1/2}}
        \|f\|_{\BMOA}.
\end{align*}
Therefore $P_{N,r}\to C_\varphi$ in operator norm,
and $C_\varphi$ is compact.

The same estimate shows that every function in
$\ran C_\varphi$ is a norm limit of polynomials.
Since the norm closure of the polynomials in $\BMOA$
is $\VMOA$ \cite[Section~1]{Papadimitrakis}, we have
\[
  \ran C_\varphi\subseteq\VMOA.
\]
Conversely, every polynomial $p$ belongs to
$\ran C_\varphi$, since
\[
  C_\varphi(p(\cdot/r))=p.
\]
It follows that
\[
  \overline{\ran C_\varphi}^{\,\|\cdot\|_{\BMOA}}
  =\VMOA.
\]

As $\varphi$ is nonconstant, $C_\varphi$ is injective.
A compact injective operator on an infinite-dimensional
Banach space cannot have closed range. Thus
$\ran C_\varphi$ is a proper dense subspace of $\VMOA$.
Finally, Theorem~\ref{thm:closure} implies that $\VMOA$
has infinite codimension in $\BMOA$, since the compact
operator $C_\varphi$ is not Fredholm. Alternatively,
Lemma~\ref{lem:trace} gives this conclusion directly:
each of its trace maps sends $\VMOA$ into $c_0$, by
polynomial approximation and uniform boundedness of the
normalized evaluations, so $\BMOA/\VMOA$ admits a bounded
surjection onto $\ell^\infty/c_0$.
\end{example}

\noindent\textbf{Use of Generative-AI tools declaration.} The authors used artificial intelligence tools for language editing, LATEX formatting, and limited assistance with individual mathematical arguments. The overall proof strategy and mathematical development are the authors’ own. All mathematical content was independently reviewed and verified by the authors, who take full responsibility for the final manuscript.

\noindent\textbf{Data Availability.} Data sharing is not applicable to this article, as no datasets were generated or analyzed during the current study.

\bigskip

\noindent\textbf{Conflict of interest.} The authors declare no competing interests.

\end{document}